\pdfoutput=1
\documentclass[reqno,11pt,a4paper,fleqn]{amsart}
\usepackage[T1]{fontenc}
\IfFileExists{mlmodern.sty}{\usepackage{mlmodern}}{\usepackage{lmodern}}
\usepackage{etoolbox}
\makeatletter
\patchcmd{\@setauthors}{\MakeUppercase{\authors}}{\normalsize\scshape\authors}{}{}
\patchcmd{\@settitle}{\bfseries}{\Large\scshape}{}{}
\patchcmd{\@settitle}{\uppercasenonmath\@title}{}{}{}
\makeatother

\usepackage{amsmath, amsthm, amssymb, amsfonts}
\usepackage{mathtools}
\usepackage[english]{babel}
\usepackage{cite}
\usepackage{enumerate}
\usepackage{enumitem}
\usepackage{xcolor}
\usepackage{tikz}
\usepackage[hang,flushmargin]{footmisc}
\usepackage[colorlinks=true,urlcolor=blue, citecolor=blue,linkcolor=blue,linktocpage,pdfpagelabels, bookmarksnumbered,bookmarksopen]{hyperref}

\numberwithin{equation}{section}

\newtheorem*{theorem1}{Theorem A}

\newcommand{\R}{\mathbb{R}}
\newcommand{\cH}{\mathcal H}
\newcommand{\de}{\partial}
\newcommand{\eps}{\varepsilon}
\newcommand{\Om}{\Omega}
\newcommand{\cE}{\mathcal E}
\newcommand{\ES}{\mathcal E_{S}}
\newcommand{\la}{\lambda}

\DeclareMathOperator{\dist}{dist}
\DeclareMathOperator{\diam}{diam}

\newif\ifboxedstatements
\boxedstatementsfalse

\makeatletter
\newif\ifstampa
\stampatrue

\definecolor{thmcol}{RGB}{35, 70, 125}
\definecolor{defcol}{RGB}{40, 120, 90}
\definecolor{remcol}{RGB}{185, 110, 30}

\newcommand{\nameTheorem}{Theorem}
\newcommand{\nameProposition}{Proposition}
\newcommand{\nameLemma}{Lemma}
\newcommand{\nameCorollary}{Corollary}
\newcommand{\nameConjecture}{Conjecture}
\newcommand{\nameDefinition}{Definition}
\newcommand{\nameAssumption}{Assumption}
\newcommand{\nameRemark}{Remark}
\newcommand{\nameExample}{Example}

\ifboxedstatements
\RequirePackage{xcolor}
\RequirePackage{tcolorbox}
\tcbuselibrary{skins,breakable,xparse}

\newcommand{\tcbsetlabel}{\protected@edef\@currentlabel{\thetcbcounter}}

\tcbset{
  labelbox/.style={
    enhanced, breakable,
    arc=3mm, outer arc=3mm,
    boxrule=0.5pt, leftrule=2.5pt,
    colframe=#1, colback=#1!3,
    left=8pt, right=8pt, top=11pt, bottom=7pt,
    before skip=16pt plus 2pt, after skip=12pt plus 2pt,
    before upper={\setlength{\parindent}{0pt}\tcbsetlabel},
    attach boxed title to top left={xshift=6mm, yshift=-\tcboxedtitleheight/2},
    boxed title style={
      enhanced, arc=2.5mm, boxrule=0pt,
      colback=#1, colframe=#1,
      left=5pt, right=5pt, top=1.5pt, bottom=1.5pt,
      drop fuzzy shadow={black!35},
    },
    coltitle=white,
    fonttitle=\sffamily\bfseries\small,
  },
  labelboxlight/.style={
    labelbox=#1,
    colback=white, boxrule=0pt, leftrule=0pt, frame hidden,
    borderline={0.6pt}{0pt}{#1, dash pattern=on 3pt off 2pt},
    boxed title style={
      enhanced, arc=2.5mm, boxrule=0.6pt,
      colback=white, colframe=#1,
      left=5pt, right=5pt, top=1.5pt, bottom=1.5pt, no shadow,
    },
    coltitle=#1,
  },
}
\ifstampa
  \tcbset{
    labelbox/.append style={
      colback=white, leftrule=0.5pt, boxrule=0.5pt,
      boxed title style={colback=white, colframe=#1, boxrule=0.6pt, no shadow},
      coltitle=#1,
    },
  }
\fi

\newcommand{\boxtitle}[2]{#1~\thetcbcounter
  \IfValueT{#2}{\enspace\textperiodcentered\enspace\mdseries#2}}

\DeclareTColorBox[auto counter]{theorem}{o}
  {labelbox=thmcol, fontupper=\itshape, title={\boxtitle{\nameTheorem}{#1}}}
\DeclareTColorBox[auto counter, number within=section]{lemma}{o}
  {labelbox=thmcol, fontupper=\itshape, title={\boxtitle{\nameLemma}{#1}}}
\DeclareTColorBox[use counter from=lemma]{prop}{o}
  {labelbox=thmcol, fontupper=\itshape, title={\boxtitle{\nameProposition}{#1}}}
\DeclareTColorBox[use counter from=lemma]{corollary}{o}
  {labelbox=thmcol, fontupper=\itshape, title={\boxtitle{\nameCorollary}{#1}}}
\DeclareTColorBox[use counter from=lemma]{conjecture}{o}
  {labelbox=thmcol, fontupper=\itshape, title={\boxtitle{\nameConjecture}{#1}}}
\DeclareTColorBox[use counter from=lemma]{definition}{o}
  {labelbox=defcol, title={\boxtitle{\nameDefinition}{#1}}}
\DeclareTColorBox[use counter from=lemma]{assumption}{o}
  {labelbox=defcol, title={\boxtitle{\nameAssumption}{#1}}}
\DeclareTColorBox[use counter from=lemma]{remark}{o}
  {labelboxlight=remcol, title={\boxtitle{\nameRemark}{#1}}}
\DeclareTColorBox[use counter from=lemma]{example}{o}
  {labelboxlight=remcol, title={\boxtitle{\nameExample}{#1}}}
\else
\theoremstyle{plain}
\newtheorem{theorem}{\nameTheorem}
\newtheorem{lemma}{\nameLemma}[section]
\newtheorem{prop}[lemma]{\nameProposition}
\newtheorem{corollary}[lemma]{\nameCorollary}

\theoremstyle{definition}

\newtheorem{remark}[lemma]{\nameRemark}

\fi

\makeatother

\title[Sharp efficiency bounds]{
Sharp bounds for the efficiency of the first Dirichlet eigenfunction in the plane}

\author{F. Della Pietra}
\address[F.~Della Pietra]{Università degli Studi di Napoli Federico II, Dipartimento di Matematica e Applicazioni ``R.~Caccioppoli'', Via Cintia, Complesso Universitario Monte S.~Angelo, 80126 Napoli, Italy.}
\email{f.dellapietra@unina.it}
\date{}

\begin{document}

\begin{abstract}
Let $\Om$ be a bounded domain in $\R^{2}$, and let $u>0$ be its first Dirichlet eigenfunction, with $\sup_\Om u=1$. We prove that, if $\Om$ has at most one hole, then
\[
 E(\Om)=\frac1{|\Om|}\int_\Om u\,dx<\frac2\pi,
\]
and that the constant $2/\pi$ is optimal. This extends the Payne--Stakgold inequality for convex domains. More precisely, the decreasing rearrangement $u^*$ of $u$ satisfies $0<\cos(\pi r/2)-u^*(r|\Om|)\le2\pi\big(2/\pi-E(\Om)\big)$ for $0<r<1$. Furthermore, if $\Om$ is simply connected, then
\[
 E(\Om)<\frac2\pi-\frac{2}{\la_1(\Om)|\Om|},
\]
and the order of the remainder term is optimal; the value $2/\pi$ remains optimal in this class, even among star-shaped domains. Finally, we give a direct proof, with an explicit constant, that the supremum of $E$ among planar convex domains is strictly less than $2/\pi$.
\end{abstract}

\maketitle

\pagestyle{plain}
\raggedbottom
\begin{center}
\begin{minipage}{.85\textwidth}
\tableofcontents
\end{minipage}
\end{center}

\section{Introduction}
\label{sec:introduction}
Let $\Om$ be a bounded domain of $\R^2$, and let $u$ be the positive solution of
\begin{equation}
\label{eq:dirichlet}
 -\Delta u=\la_1(\Om)u\quad\text{in }\Om,\qquad
 u\in H^1_0(\Om),\qquad \sup_\Om u=1,
\end{equation}
where $\la_1(\Om)$ denotes the first Dirichlet eigenvalue of $-\Delta$. The mean value of $u$,
\[
 E(\Om)=\frac1{|\Om|}\int_\Om u\,dx,
\]
is also called the \emph{efficiency} of $\Om$. Clearly $0<E(\Om)<1$ and $E$ is invariant under rigid motions and dilations.

In 1973 Payne and Stakgold \cite{payne_stakgold1973} proved that for convex bounded domains
\begin{equation}
\label{effintro}
 E(\Om)\le\frac2\pi.
\end{equation}
The constant on the right-hand side is the efficiency of an interval. Their proof relies on the gradient estimate $|\nabla u|^2\le\la_1(\Om)(1-u^2)$.
The same estimate, and hence \eqref{effintro}, holds in any dimension for convex domains and, more generally, for smooth mean convex domains
\cite{sperb,dpdbg}. 

More recently, several new results on the behavior of the efficiency have been proved. For planar convex domains, \cite[Theorem 3]{DP} gives in particular
\begin{equation}
\label{eq:DProot}
 E(\Om)\le\frac2\pi\sqrt{1-\frac{\pi^2}{2\la_1(\Om)\diam(\Om)^2-\pi^2}}\,.
\end{equation}
The right-hand side tends to $2/\pi$ as $\la_1(\Om)\diam(\Om)^2\to\infty$, that is, for thin domains. Nevertheless, in the planar convex case $E$ has a maximum strictly less than $2/\pi$ \cite[Theorem 5]{DP}. Moreover, if the ratio of diameter to inradius tends to infinity along a sequence of convex domains, the upper limit of their efficiencies is at most $4/\pi^2$ \cite[Theorem 4]{DP}. The maximizers in the convex class seem not to be known yet.

On the other hand, the efficiency of thin annuli tends to $2/\pi$ \cite{payne_stakgold1973,vdBDPDBG}. Payne and Stakgold conjectured that $2/\pi$ is the largest possible value of the efficiency; actually, without any restriction on the topology of $\Om$, the supremum is $1$ \cite[Theorem 2]{vdBBK}.

In this paper we answer in the affirmative two questions raised in \cite{DP}. Does \eqref{effintro} hold for simply connected domains? Is $2/\pi$ optimal in this class?

\medskip
In order to describe the results of this paper, for $0\le t<1$ we put
\[
 \Om_t=\{x\in\Om\colon u(x)>t\},\qquad
 \mu(t)=|\Om_t|.
\]
Let $u^*$ be the decreasing rearrangement of $u$, that is, $u^*(\sigma)=\inf\{t\in[0,1]\colon\mu(t)\le\sigma\}$ for $0<\sigma<|\Om|$. For $u=\cos x_2$ in the strip $\R\times(-\pi/2,\pi/2)$ the corresponding function, computed per unit length, is $\cos(\sigma/2)$ for $0<\sigma<\pi$; its value at $\sigma=\pi r$ is $\cos(\pi r/2)$.

By a \emph{hole} of a bounded open set $G$ we mean a bounded connected component of $\R^2\setminus G$. A bounded planar domain is simply connected if and only if it has no holes.

\begin{theorem}
\label{thm:onehole}
Let $\Om\subset\R^2$ be a bounded domain with at most one hole. Then the function $t\mapsto\mu(t)/\arccos t$ is strictly decreasing on $[0,1)$. Moreover,
\begin{equation}
\label{eq:strip-rearrangement}
 0<\cos\frac{\pi r}{2}-u^*(r|\Om|)\le2\pi\left(\frac2\pi-E(\Om)\right),\qquad 0<r<1.
\end{equation}
For each $r\in(0,1)$, $\cos(\pi r/2)$ is the supremum of $u^*(r|\Om|)$ among bounded domains $\Om$ with exactly one hole, and it is not attained.
\end{theorem}
In the strip the ratio $\mu(t)/\arccos t$ is constant, per unit length. Since $\int_0^1u^*(r|\Om|)\,dr=E(\Om)$, the first inequality in \eqref{eq:strip-rearrangement} gives $E(\Om)<2/\pi$, and the mean value over $(0,1)$ of the difference in \eqref{eq:strip-rearrangement} is $2/\pi-E(\Om)$. Hence the second inequality is of optimal order: the supremum of the difference is comparable to its mean. The monotonicity also yields sharp inequalities between the $L^p$ norms of $u$ (Corollary~\ref{cor:strip-moments}). Finally, the mean of $u$ on each superlevel set is smaller than the corresponding mean in the strip, and the difference is bounded in terms of $2/\pi-E(\Om)$ at every level (Proposition~\ref{prop:means}).

If $\Om$ is simply connected we obtain the following:

\begin{theorem}
\label{thm:main}
Let $\Om$ be a bounded simply connected domain of $\R^2$. Then
\begin{equation}
\label{eq:remainder}
\frac{2}{\la_1(\Om)|\Om|}< \frac2\pi-E(\Om).
\end{equation}
\end{theorem}

Theorems~\ref{thm:onehole} and~\ref{thm:main} do not require any regularity of $\de\Om$. The estimate \eqref{eq:remainder} fails for thin annuli (Remark~\ref{rem:annuli}). For planar convex domains it improves \eqref{eq:DProot} (Remark~\ref{rem:DPcomparison}). In the sequel we put
\[
 B=B(\Om)=\la_1(\Om)|\Om|.
\]

\begin{theorem}
\label{thm:sharp}
It holds that
\[
\sup\{E(\Om),\;\Om\text{ bounded simply connected domain in }\R^{2}\}=\frac{2}{\pi}.
\]
The supremum is not attained. The same holds for star-shaped domains. In the simply connected case the order $B^{-1}$ in \eqref{eq:remainder} is optimal.

More precisely, for every $L\ge8$ and $0<\gamma\le1/8$ there exists a simply connected nonconvex polygon $\Om$ such that
\begin{gather}
\label{eq:trapB}
 2\pi L<B(\Om)<2\pi L+6\pi^2\gamma^{-1/3},\\
\label{eq:order}
 \frac2B<\frac2\pi-E(\Om)<\frac{12\pi\gamma^{-1/3}}B .
\end{gather}
If $\gamma\le1/L$, the polygon is star-shaped.
\end{theorem}

The polygon consists of a rectangle of length $2L$ and width $\pi$ with a trapezoid attached to each end. The slopes of the oblique sides are $\pm\gamma$ (Figure~\ref{fig:trapezoids}).

In particular, \eqref{eq:trapB} and \eqref{eq:order} give
\[
 \begin{aligned}
 \gamma=1/8 &\qquad\Longrightarrow\qquad
 2<B\left(\frac2\pi-E(\Om)\right)<24\pi,\\
 \gamma=1/L &\qquad\Longrightarrow\qquad
 0<\frac2\pi-E(\Om)<6L^{-2/3}.
 \end{aligned}
\]
Moreover, for all $L$ and $\gamma$ as in Theorem~\ref{thm:sharp}, by \eqref{eq:strip-rearrangement} and \eqref{eq:order},
\begin{equation}
\label{eq:alllevels}
 \sup_{0<r<1}\left(\cos\frac{\pi r}{2}-u^*(r|\Om|)\right)
 <\frac{24\pi^2\gamma^{-1/3}}{B}.
\end{equation}
The same estimates hold for suitable nonconvex domains with analytic boundary (Remark~\ref{rem:analytic}). For general bounded domains, a lower bound of order $B^{-1}$ for $1-E(\Om)$ is known \cite[Theorem 3(iii)]{vdBBK}. The infimum of $E$ is zero even in the convex case \cite{vdBDPDBG,DP}. On the other hand, by the results of Kohler-Jobin \cite[(28)]{KJ81} and Chiti \cite{chiti}, $E(\Om)\ge2\pi j_{0,1}J_1(j_{0,1})/B$ for every bounded planar domain, with equality for the disk; see also \cite{vdBDPDBG}. Here $j_{0,1}$ is the first positive zero of the Bessel function $J_0$.

As an application, we give a direct proof, with an explicit constant, that the supremum of $E$ among planar convex domains is strictly less than $2/\pi$ (Proposition~\ref{prop:convex}). This recovers the strict inequality of \cite[Theorem 5]{DP}, which was obtained there through the asymptotic analysis of thin domains.

\medskip
\emph{Idea of the proof.}
For each $t\in[0,1)$ we determine $A=A(t)$ and $s=s(t)$ such that
\[
 t=A\cos s,\qquad \frac{1}{\mu(t)}\int_{\Om_t}u\,dx=\frac1s\int_0^s A\cos\sigma\,d\sigma .
\]
For the strip $A\equiv1$. The main point is to prove that $A$ is
strictly increasing from $\pi E(\Om)/2$ to $1$. To this aim we use the
inner parallel curves of $\Om_t$ to construct a function of the distance
from $\de\Om_t$ having the above cosine as a profile. Its boundary value
and its mean coincide with those of $u$ on $\Om_t$. Replacing $u$ by this
function in $\Om_t$ and applying the Rayleigh principle, we prove the
monotonicity of $A$. The assertions of Theorem~\ref{thm:onehole} then
follow by elementary computations. If $\Om$ is simply connected, the decrease in
length of the inner parallel curves yields a further term in the estimate
of $A'$. Integrating it, we obtain a lower bound, at every level, for the
difference between the mean of $u$ on $\Om_t$ and the corresponding mean in
the strip (Proposition~\ref{prop:remainder} and \eqref{eq:deficitA}),
and Theorem~\ref{thm:main} is the case $t=0$.

For Theorem~\ref{thm:sharp} we choose the length of the trapezoids so that
$\la_1(\Om)=1$, which is the value for the strip. This makes the projection
of $u$ onto $\cos x_2$ constant along the rectangle. A similar shape was
suggested by the numerical computations of Unger reported in
\cite[p.~297]{payne_stakgold1973} for contractible regions in $\R^3$ with
prescribed $\la_1(\Om)^{3/2}|\Om|$.

\medskip
\emph{Structure of the paper.}
In Section~\ref{sec:prel} we collect the properties of the superlevel sets
of $u$ and of their inner parallel sets, and we derive a differential
inequality for the mean of $u$ on $\Om_t$. In Section~\ref{sec:onelevel} we define $s(t)$ and
$A(t)$ and prove that $A$ is strictly increasing.
Theorem~\ref{thm:onehole} is proved in Section~\ref{sec:comparison},
together with the comparison of the mean of $u$ on $\Om_t$ with the
corresponding mean in the strip and the consequences for the $L^p$ norms of $u$.
Section~\ref{sec:remainder} contains the estimate of the remainder at every
level and the proof of Theorem~\ref{thm:main}. In Section~\ref{sec:sharp}
we construct the polygons of Theorem~\ref{thm:sharp} and prove their
properties. Section~\ref{sec:convex} contains an application to planar
convex domains.

\section{Notation and preliminaries}
\label{sec:prel}
For $0\le t<1$ we denote by
\[
 \cE(t)=\frac{1}{\mu(t)}\int_{\Om_t}u\,dx
\]
the mean of $u$ on the superlevel set $\Om_t$. Note that $\cE(0)=E(\Om)$.

Throughout Sections~\ref{sec:prel}--\ref{sec:remainder}, $\Om$ is a bounded planar domain with at most one hole and $\la=\la_1(\Om)$. We assume, without loss of generality, that the hole does not consist of a single point, having zero $H^1$-capacity in the plane. Hence the Dirichlet space, the eigenvalue and the means $\cE(t)$ are unchanged, as is the supremum of $u$ by continuity at the added point.

\subsection{The superlevel sets}
We extend $u$ by zero outside $\Om$. By the above convention no component
of $\R^2\setminus\Om$ is a single point, hence every point of $\de\Om$ is
regular for the Dirichlet problem. Let $\zeta\in H^1_0(\Om)$ be the solution
of $-\Delta\zeta=1$ in $\Om$. Since $0<u\le1$, the comparison principle gives
$0<u\le\la\zeta$. As $\zeta$ vanishes continuously on $\de\Om$, $u$ is continuous
in $\R^2$.
Therefore $u$ attains its maximum and $\{u\ge t\}$ is a compact subset of
$\Om$ for every $t>0$. By Sard's theorem almost every $t\in(0,1)$ is a
regular value of $u$, that is, $\nabla u\ne0$ on $\{u=t\}$. For such $t$,
$\de\Om_t=\{u=t\}$ is a finite union of disjoint smooth closed curves. Even
if $\Om$ is simply connected, $\Om_t$ need not be connected.

\begin{lemma}
\label{lem:holes}
Let $t\in(0,1)$ be a regular value of $u$. Then every hole of $\Om_t$
contains a hole of $\Om$. In particular, the number of holes of $\Om_t$
does not exceed the number of holes of $\Om$, and if $\Om$ is simply
connected, then $\Om_t$ has no holes.
\end{lemma}
\begin{proof}
Let $\Gamma$ be a hole of $\Om_t$. It is compact,
$\de\Gamma\subset\{u=t\}$ and $\Gamma$ is the closure of its interior by
smoothness of $\de\Om_t$. If $\Gamma\subset\Om$, the strong minimum
principle gives $u>t$ in the interior of $\Gamma$, while $u\le t$ in
$\Gamma$, a contradiction. Thus $\Gamma$ meets $\R^2\setminus\Om$ and
contains the entire connected component of $\R^2\setminus\Om$ through any
such point. This component is bounded, hence it is a hole of $\Om$, and
distinct holes of $\Om_t$ contain distinct holes of $\Om$.
\end{proof}
\subsection{Inner parallel sets}
\label{sec:parallel}
Let $G\subset\R^{2}$ be a bounded open set with smooth boundary and with finitely many connected components. We denote by $\ell(G)=\cH^{1}(\de G)$ its perimeter, and we set
\begin{gather*}
d(x)=\dist(x,\de G),\qquad \rho=\max_{\overline G}d,\\
L(r)=\cH^{1}\left(\{x\in G\colon d(x)=r\}\right),\quad 0<r<\rho.
\end{gather*}
That is, $L(r)$ is the length of the inner parallel curve at distance $r$ from $\de G$, and we put $L(0)=\ell(G)$. The function $d$ is Lipschitz continuous, with $|\nabla d|=1$ a.e.\ in $G$, so that by the coarea formula
\begin{equation}
\label{eq:coaread}
\int_{G}g(d(x))\,dx=\int_{0}^{\rho}g(r)L(r)\,dr
\end{equation}
for every bounded Borel function $g$.

For a connected set $G$ with $h$ holes and $r$ sufficiently small, integration of the curvature along $\de G$ gives $L(r)=L(0)+2\pi(h-1)r$. For arbitrary $r$ we shall use the following result, which also applies to disconnected sets.

\begin{theorem1}[Makai, Sz.-Nagy]
Let $G$ be as above, and assume that $G$ has at most $h$ holes. Then
\begin{equation*}
\label{eq:parallel}
L(r)\le L(0)+2\pi(h-1)\,r\qquad\text{for a.e. }r\in(0,\rho).
\end{equation*}
\end{theorem1}
See Makai \cite{makai} and Sz.-Nagy \cite[Satz 2$'$, (15)]{SzN}, where the inequality is stated for the one-sided derivatives of $r\mapsto|\{x\in G\colon d(x)<r\}|$, which coincide with $L(r)$ for a.e.\ $r$ by \eqref{eq:coaread}. A formulation in terms of the perimeter is in \cite[Theorem 3.6, (3.8)]{BBP}. By Lemma~\ref{lem:holes}, for $G=\Om_t$ at a regular level we have,
for a.e.\ $r\in(0,\rho)$,
\begin{equation}
\label{eq:parallel01}
\begin{aligned}
L(r)&\le L(0)-2\pi r&&\text{if $\Om$ has no holes},\\
L(r)&\le L(0) &&\text{if $\Om$ has at most one hole}.
\end{aligned}
\end{equation}
Equality holds for disks and annuli, respectively. If $G$ is connected and has two or more holes, $L(r)>L(0)$ for small $r>0$.

\subsection{A differential inequality for the mean value}
Set $m(t)=\int_{\Om_{t}}u\,dx=\mu(t)\cE(t)$, and for each regular value $t$ put
\begin{equation*}
\label{eq:Ptheta}
 \ell(t)=\ell(\Om_t),\qquad \theta(t)=\sqrt\la\frac{\mu(t)}{\ell(t)} .
\end{equation*}
\begin{lemma}
\label{lem:coarea}
The function $\cE$ is locally absolutely continuous in $[0,1)$ and nondecreasing, and
\begin{equation}
\label{eq:range}
t<\cE(t)\le1\qquad\text{for every }t\in[0,1).
\end{equation}
Moreover, for a.e. $t\in(0,1)$,
\begin{equation}
\label{eq:ode1}
\cE'(t)\ge\frac{1}{\theta(t)^{2}}\left(1-\frac{t}{\cE(t)}\right).
\end{equation}
\end{lemma}
\begin{proof}
The bounds in \eqref{eq:range} follow from $t<u\le1$ in $\Om_t$. Since $u$ is analytic and nonconstant, its critical set has measure zero. By the coarea formula $\mu$ and $m$ are absolutely continuous on $[0,1]$ and, for a.e.\ $t\in(0,1)$,
\[
 -\mu'(t)=\int_{\{u=t\}}\frac{d\cH^1}{|\nabla u|},\qquad m'(t)=t\mu'(t).
\]
Hence by Cauchy--Schwarz and integrating \eqref{eq:dirichlet}, for a.e. regular value $t$
\begin{equation}
\label{eq:flux}
\ell(t)^{2} =\left(\int_{\de\Om_{t}}d\mathcal H^{1}\right)^{2}
\le -\mu'(t)\int_{\de\Om_{t}}|\nabla u|d\mathcal H^{1} =
 -\la m(t)\mu'(t).
\end{equation}
On the other hand, since $\mu(t)>0$ for $t<1$, we have
\begin{equation}
\label{eq:Eprime}
 \cE'(t)=-\frac{\mu'(t)}{\mu(t)}\big(\cE(t)-t\big)\ge0 .
\end{equation}
Substituting \eqref{eq:flux} in \eqref{eq:Eprime} we obtain \eqref{eq:ode1}.
\end{proof}
\begin{remark}[The strip]
\label{rem:strip1}
In the strip $S=\R\times(-\pi/2,\pi/2)$, with $u=\cos x_{2}$, the gradient is constant on each level line, and the Cauchy--Schwarz inequality above is an equality. Per unit length we have $\mu(t)=2\arccos t$ and $\ell(t)=2$. Since $\la=1$, this gives $\theta(t)=\arccos t$. Up to the factor $\sqrt\la$, the quantity $\theta(t)$ is the half-width of the superlevel set. The mean of $u$ on the superlevel set, computed per unit length, is
\begin{equation}
\label{eq:ES}
 \ES(t)=\frac{1}{\arccos t}\int_0^{\arccos t}\cos\sigma\,d\sigma
 =\frac{\sqrt{1-t^2}}{\arccos t},\qquad 0\le t<1.
\end{equation}
We have $\ES(0)=2/\pi$, and we set $\ES(1)=1$. With $\theta(t)=\arccos t$, \eqref{eq:ode1} is an identity for $\ES$.
\end{remark}

\section{Comparison with the strip}
\label{sec:onelevel}
\subsection{The comparison function}
For $0\le t<1$ let $s=s(t)\in(0,\pi/2]$ and $A=A(t)>0$ be determined by
\begin{equation}
\label{eq:profile}
 \frac{t}{\cE(t)}=s\cot s,\qquad A=\frac{s}{\sin s}\cE(t).
\end{equation}
On $\Om_t$ the function $u$ has boundary value $t$ and mean value
$\cE(t)$. The parameters $s$ and $A$ are chosen so that the function $Af$, where
$f(q)=\cos(s(1-q))$ for $q\in[0,1]$, has the same two properties, that
is, $Af(0)=t$ and $A\int_0^1 f\,dq=\cE(t)$:
\begin{equation}
\label{eq:amplitude}
 t=A\cos s,\qquad \cE(t)=A\frac{\sin s}{s}.
\end{equation}
We call $s$ the angle and $A$ the amplitude. In the strip these
conditions give $A=1$ and $s=\arccos t$.

In the sequel we will use
\[
 P(s)=\sin s-s\cos s,\quad D(s)=s-\sin s\cos s,\quad N(s)=s^2-\sin^2s.
\]
They are positive on $(0,\pi/2]$. %
Since $(s\cot s)'=-D(s)/\sin^2s<0$, the first equation in \eqref{eq:profile} has a unique solution by \eqref{eq:range}. On each compact subinterval in $[0,1)$ the ratio $t/\cE(t)$ stays bounded away from $1$. Thus $s$ and $A$ are locally absolutely continuous on $[0,1)$ and
\begin{equation}
\label{eq:endpoints}
 s(0)=\frac\pi2,\quad A(0)=\frac\pi2 E(\Om),\qquad
 s(1^-)=0,\quad A(1^-)=1,
\end{equation}
where the limits follow from $t<\cE(t)\le1$.

\subsection{The variational estimate}
Let $\chi=1$ if $\Om$ is simply connected and $\chi=0$ if $\Om$ has one hole, with the convention of Section \ref{sec:prel}. 

We now compare $s(t)$ with $\theta(t)$. In the strip the two quantities coincide.
\begin{prop}
\label{prop:onelevel}
For every regular value $t\in(0,1)$ we have $0<\theta(t)<s(t)$ and
\begin{equation}
\label{eq:key}
 \frac1{\theta(t)^2}-\frac1{s(t)^2}
 \ge \frac{2\pi\chi}{\la\mu(t)}\frac{N(s(t))}{s(t)D(s(t))}.
\end{equation}
\end{prop}
\begin{proof}
Fix a regular value $t\in(0,1)$; we omit the dependence on $t$ where possible. %
Let $d$, $\rho$ and $L$ be as in
Subsection~\ref{sec:parallel}, with $G=\Om_t$, and
\[
 a(r)=|\{x\in\Om_t\colon d(x)<r\}|=\int_0^rL(y)\,dy,
 \qquad 0\le r\le\rho.
\]
Since $\rho=\max_{\Omega_{t}} d$%
, the function $a$ increases
from $0$ to $a(\rho)=\mu$. By \eqref{eq:coaread}
\begin{equation}
\label{eq:push}
 \int_{\Om_t}g(a(d(x)))\,dx=\int_0^\rho g(a(r))L(r)\,dr=\int_0^\mu g(a)\,da
\end{equation}
for every continuous $g$. By \eqref{eq:parallel01},
$0\le L(r)\le\ell-2\pi\chi r$ for a.e.\ $r\in(0,\rho)$. Hence
$a(r)\le\ell r-\pi\chi r^2$ and
\begin{equation}
\label{eq:parallelSquare}
 L(r)^2\le(\ell-2\pi\chi r)^2=\ell^2-4\pi\chi(\ell r-\pi\chi r^2)
 \le\ell^2-4\pi\chi\,a(r).
\end{equation}

Now let $k=s/\mu$ and
\[
 \psi(a):=A\cos\big(k(\mu-a)\big),\qquad 0\le a\le\mu ,
\]
that is, $\psi(a)=Af(a/\mu)$. Then $\psi''=-k^2\psi$ and $\psi'(\mu)=0$, while \eqref{eq:amplitude}
gives $\psi(0)=t$ and $\int_0^\mu\psi\,da=\mu\,\cE(t)=m$. Multiplying
the equation by $\psi$ and integrating by parts, with
$\psi'(0)=k^2\int_0^\mu\psi\,da=k^2m$, we get
\begin{equation}
\label{eq:psi}
 \int_0^\mu\psi'^2\,da=k^2\Big(\int_0^\mu\psi^2\,da-tm\Big).
\end{equation}

Let $w=\psi(a(d))$ in $\Om_t$. Since $w=t=u$ on $\de\Om_t$, the function
\[
 v=\begin{cases} w &\text{in }\Om_t,\\ u &\text{in }\Om\setminus\Om_t
 \end{cases}
\]
belongs to $H^1_0(\Om)$. Hence
\begin{equation}
\label{eq:quotient}
 \la\le\frac{\int_\Om|\nabla v|^2\,dx}{\int_\Om v^2\,dx}
 =\frac{\int_{\Om_t}|\nabla w|^2\,dx
        +\int_{\Om\setminus\Om_t}|\nabla u|^2\,dx}
       {\int_{\Om_t}w^2\,dx+\int_{\Om\setminus\Om_t}u^2\,dx}.
\end{equation}
Multiplying $-\Delta u=\la u$ by $u-t$ and integrating over $\Om_t$, we
get $\int_{\Om_t}|\nabla u|^2\,dx=\la\int_{\Om_t}u^2\,dx-\la tm$. Since
$\int_\Om|\nabla u|^2\,dx=\la\int_\Om u^2\,dx$, it follows that
\[
 \int_{\Om\setminus\Om_t}|\nabla u|^2\,dx
 =\la\int_{\Om\setminus\Om_t}u^2\,dx+\la tm .
\]
Thus \eqref{eq:quotient} becomes
\begin{equation}
\label{eq:rayleigh}
 0\le\int_{\Om_t}|\nabla w|^2\,dx
   -\la\Big(\int_{\Om_t}w^2\,dx-tm\Big).
\end{equation}
On the other hand, $a'(r)=L(r)$ for all $r$ outside a null set
$Z\subset(0,\rho)$, and by \eqref{eq:coaread}
$|\{x\in\Om_t\colon d(x)\in Z\}|=\int_Z L(r)\,dr=0$. Since
$|\nabla d|=1$ a.e., we get $|\nabla w|=\psi'(a(d))L(d)$ a.e.\ in
$\Om_t$. By \eqref{eq:push}, \eqref{eq:parallelSquare} and
\eqref{eq:psi}, the right-hand side of \eqref{eq:rayleigh} is at most
\begin{multline*}
 \int_0^\mu(\ell^2-4\pi\chi a)\,\psi'^2\,da
   -\la\Big(\int_0^\mu\psi^2\,da-tm\Big)\\
 =\Big(\ell^2-\frac{\la}{k^2}\Big)\int_0^\mu\psi'^2\,da
   -4\pi\chi\int_0^\mu a\,\psi'^2\,da .
\end{multline*}
Since $\ell^2=\la\mu^2/\theta^2$ and $k=s/\mu$, dividing by
$\la\mu^2\int_0^\mu\psi'^2\,da$ we obtain
\[
 \frac1{\theta^2}-\frac1{s^2}\ge\frac{4\pi\chi}{\la\mu^2}\,
 \frac{\int_0^\mu a\,\psi'^2\,da}{\int_0^\mu\psi'^2\,da} .
\]
This is \eqref{eq:key}, because
\[
 \int_0^\mu\psi'^2\,da=\frac{A^2}{2\mu}\,sD(s),\qquad
 \int_0^\mu a\,\psi'^2\,da=\frac{A^2}{4}\,N(s).
\]

\emph{Strict inequality.} If $\chi=1$, the right-hand side of
\eqref{eq:key} is positive and $\theta<s$. Let $\chi=0$ and suppose
$\theta=s$. Then all the inequalities above are equalities. In
particular, $v$ attains the minimum of the Rayleigh quotient, so it is a
multiple of $u$. Since $v=u$ on $\{u<t\}$, we have $w=u$ in $\Om_t$.
Moreover $L(d)=\ell$ a.e.\ in $\Om_t$, because $\psi'>0$ on $[0,\mu)$.
Since $L$ is continuous near zero and $L(0)=\ell>0$, we get $L(r)=\ell$
and $a(r)=\ell r$ for all small $r$. As $k\ell=\sqrt\la$,
\[
 u=A\cos(s-\sqrt\la\,d)\qquad\text{near }\de\Om_t .
\]
There $d$ is smooth and
$-\Delta u=\la u-\sqrt\la\,A\sin(s-\sqrt\la\,d)\,\Delta d$. Hence
$\Delta d=0$ near $\de\Om_t$. But on $\de\Om_t$ the function $-\Delta d$
is the curvature, which cannot vanish identically on a closed curve.
\end{proof}

\begin{remark}
Trial functions depending only on the area between the boundary and the
inner parallel curves were used by P\'olya \cite{polya} to prove that
$\la_1(G)\le\frac{\pi^2}{4}\,\frac{\ell(G)^2}{|G|^2}$ for convex sets $G$.
\end{remark}

\subsection{Monotonicity of the amplitude}
We now deduce from Proposition~\ref{prop:onelevel} that the amplitude
increases with the level. Here and in the sequel $P,D,N$ are evaluated at
$s=s(t)$.
\begin{lemma}
\label{lem:amplitude}
The function $A$ is strictly increasing in $[0,1)$, and
\begin{equation}
\label{eq:Arange}
 t<A(t)<1\qquad(0\le t<1).
\end{equation}
\end{lemma}
\begin{proof}
Differentiating \eqref{eq:amplitude} we have, for a.e.\ $t\in(0,1)$,
\[
 1=A'\cos s-As'\sin s,\qquad s^2\cE'=sA'\sin s-As'P .
\]
We obtain $As'$ from the first identity and substitute it in the second.
Since $s\sin^2s-P\cos s=D$, this gives $s^2\sin s\,\cE'=P+DA'$. On the
other hand $1-t/\cE=1-s\cot s=P/\sin s$, so that \eqref{eq:ode1} yields
\begin{equation}
\label{eq:Adot}
 P+DA'=s^2\sin s\,\cE'\ge\frac{s^2}{\theta^2}\,P
 \qquad\text{a.e.\ in }(0,1).
\end{equation}
Since $\theta<s$ by Proposition~\ref{prop:onelevel}, we get $A'>0$ a.e.
As $A$ is locally absolutely continuous, it is strictly increasing.
Hence $A(t)<A(1^-)=1$ by \eqref{eq:endpoints}, while $t=A\cos s<A$.
\end{proof}

\begin{remark}
\label{rem:bound}
At $t=0$, Lemma~\ref{lem:amplitude} and \eqref{eq:endpoints} already give
$E(\Om)=\frac2\pi A(0)<\frac2\pi$. In the next section we use the monotonicity
of $A$ at every level to prove the full statement of
Theorem~\ref{thm:onehole}.
\end{remark}

\section{Proof of Theorem \texorpdfstring{\ref{thm:onehole}}{1} and consequences}
\label{sec:comparison}
\subsection{Proof of Theorem \texorpdfstring{\ref{thm:onehole}}{1}}
We deduce Theorem~\ref{thm:onehole} from Proposition~\ref{prop:onelevel} and Lemma~\ref{lem:amplitude}. For $0\le t<1$ put
\[
 \beta(t)=\frac{\pi\mu(t)}{2|\Om|},
\]
so that $\beta(0)=\pi/2$. In the strip $\beta=s=\arccos t$.

\begin{lemma}
\label{lem:beta}
We have $\beta\le s$ in $[0,1)$ and, for a.e.\ $t\in(0,1)$,
\begin{equation}
\label{eq:betaprime}
 -\frac{\beta'}{\beta}=\frac{P+DA'}{A\,s\,P\sin s}.
\end{equation}
\end{lemma}
\begin{proof}
By \eqref{eq:Eprime}, $-\beta'/\beta=-\mu'/\mu=\cE'/(\cE-t)$. Since $\cE-t=AP/s$ by \eqref{eq:amplitude} and $s^2\sin s\,\cE'=P+DA'$ by \eqref{eq:Adot}, we get \eqref{eq:betaprime}. On the other hand, differentiating $t=A\cos s$ we have $s'/s=(A'\cos s-1)/(As\sin s)$. Since $D+P\cos s=s\sin^2s$, it follows that
\[
 \Big(\log\frac{\beta}{s}\Big)'=-\frac{A'}{A}\,\frac{\sin s}{P}\le0
 \qquad\text{a.e.\ in }(0,1),
\]
by Lemma~\ref{lem:amplitude}. As $\beta/s$ is locally absolutely continuous in $[0,1)$ and $\beta(0)=s(0)$, we conclude that $\beta\le s$.
\end{proof}

\begin{proof}[Proof of Theorem~\ref{thm:onehole}]
\emph{Step 1. Monotonicity of $\mu(t)/\arccos t$.} By \eqref{eq:flux}, $\ell^2\le-\la m\mu'$ a.e., where $m=\mu\cE$. Dividing by $\la\mu^2\cE$ and using Proposition~\ref{prop:onelevel}, for a.e.\ $t\in(0,1)$ we get
\[
 -\frac{\mu'}{\mu}\ge\frac{1}{\theta^2\cE}
 >\frac{1}{s^2\cE}
 =\frac{1}{s\sqrt{A^2-t^2}}
 >\frac{1}{\arccos t\,\sqrt{1-t^2}} .
\]
Here we used \eqref{eq:amplitude} and \eqref{eq:Arange}. Indeed, $s^2\cE=sA\sin s$ and $A\sin s=\sqrt{A^2-t^2}$, while $t<A<1$ gives $s=\arccos(t/A)\le\arccos t$. The right-hand side is the derivative of $-\log\arccos t$. Thus $\log(\mu(t)/\arccos t)$, which is locally absolutely continuous on $[0,1)$, has negative derivative a.e. Hence $\mu(t)/\arccos t$ is strictly decreasing on $[0,1)$. Since $\mu(0)=|\Om|$, we get $\beta(t)<\arccos t$ for $0<t<1$.

\emph{Step 2. Proof of \eqref{eq:strip-rearrangement}.} The function $\mu$ is continuous in $[0,1]$, as recalled in the proof of Lemma~\ref{lem:coarea}, and strictly decreasing, because $u$ is continuous and $\Om$ is connected. Hence for every $r\in(0,1)$ there is a unique $t\in(0,1)$ such that $\mu(t)=r|\Om|$, that is, $\beta(t)=\pi r/2$, and $u^*(r|\Om|)=t$. Therefore
\[
 \cos\frac{\pi r}{2}-u^*(r|\Om|)=\omega(t),\qquad \omega(t)=\cos\beta(t)-t,
\]
and $\omega>0$ in $(0,1)$ by Step 1. It remains to estimate $\omega$ from above. By \eqref{eq:betaprime}, for a.e.\ $t\in(0,1)$,
\[
 \omega'=-\beta'\sin\beta-1
 =\frac{\beta\sin\beta}{s\sin s}\,\frac{P+DA'}{AP}-1
 \le\frac{1-A}{A}+\frac{D}{P}\,\frac{A'}{A}.
\]
Here we used $A'\ge0$ and $\beta\sin\beta\le s\sin s$, which follows from Lemma~\ref{lem:beta}. Moreover $A\ge A(0)$ and $D\le2P$, because $2P-D$ vanishes at $0$ and $(2P-D)'=2\sin s\,(s-\sin s)\ge0$. Since $\omega(0)=0$, integrating over $(0,t)$ we obtain, with $A_0=A(0)=\pi E(\Om)/2$,
\[
 \omega(t)\le\frac{1-A_0}{A_0}+2\log\frac{A(t)}{A_0}
 \le\frac{3(1-A_0)}{A_0}.
\]
If $A_0\ge3/4$, the right-hand side is at most $4(1-A_0)=2\pi\big(2/\pi-E(\Om)\big)$. If $A_0<3/4$, then $4(1-A_0)>1>\omega$. This proves \eqref{eq:strip-rearrangement}.

\emph{Step 3. Optimality.} The efficiency of thin annuli tends to $2/\pi$ \cite{vdBDPDBG}. By \eqref{eq:strip-rearrangement}, along these annuli $u^*(r|\Om|)\to\cos(\pi r/2)$ for every $r\in(0,1)$. The supremum is not attained, since the first inequality in \eqref{eq:strip-rearrangement} is strict.
\end{proof}

\subsection{The mean value on the superlevel sets}
The comparison with the strip holds also for the means $\cE(t)$. Recall that $\ES$ is defined in \eqref{eq:ES}.
\begin{prop}
\label{prop:means}
Let $\Om\subset\R^2$ be a bounded domain with at most one hole. Then, for every $0\le t<1$,
\begin{equation}
\label{eq:deficitcomparison}
 0 <  \frac{3}{\pi}\left[ \ES(t)-\cE(t) \right] \le \frac2\pi-E(\Om).
\end{equation}
For each $t\in[0,1)$, $\ES(t)$ is the supremum of $\cE(t)$ among bounded domains with exactly one hole, and it is not attained.
\end{prop}
By \eqref{eq:amplitude} we have
\begin{equation}
\label{eq:dilation}
 \cE(t)=A(t)\ES\big(t/A(t)\big).
\end{equation}
So, in order to prove \eqref{eq:deficitcomparison} for fixed $t$, it suffices to compare the values of $b\mapsto b\ES(t/b)$ at $b=A(t)$ and at $b=1$. To this aim we use the following lemma.

\begin{lemma}
\label{lem:Phi}
The function $\Phi(\sigma)=D(\sigma)/(\sigma^2\sin\sigma)$ is decreasing on $(0,\pi/2]$, with $\Phi(0^+)=2/3$ and $\Phi(\pi/2)=2/\pi$.
\end{lemma}
\begin{proof}
A direct computation gives
\[
 \Phi'(\sigma)=-\frac{\cos\sigma}{\sigma^3\sin^2\sigma}\,\varphi(\sigma),
 \qquad \varphi(\sigma)=\sigma^2+\sigma\sin\sigma\cos\sigma-2\sin^2\sigma .
\]
Since $\varphi(0)=\varphi'(0)=0$ and $\varphi''(\sigma)=4\sin\sigma\,P(\sigma)>0$, we have $\varphi(\sigma)>0$ for $0<\sigma\le\pi/2$. The limit at zero follows from $D(\sigma)\sim2\sigma^3/3$.
\end{proof}

\begin{proof}[Proof of Proposition~\ref{prop:means}]
Let $0\le t<1$ and $F(b)=b\ES(t/b)$ for $t<b\le1$. Putting $\cos\sigma=t/b$, we obtain
\[
 F'(b)=\frac{\sin\sigma}{\sigma}-
 \frac{P(\sigma)\cos\sigma}{\sigma^2\sin\sigma}=\Phi(\sigma).
\]
By Lemma~\ref{lem:Phi}, $2/\pi\le F'(b)\le2/3$. Therefore, by \eqref{eq:Arange} and \eqref{eq:dilation},
\begin{equation}
\label{eq:deficitA}
 \frac2\pi(1-A(t))\le\ES(t)-\cE(t)\le\frac23(1-A(t)).
\end{equation}
Since $A(0)=\pi E(\Om)/2\le A(t)<1$ by Lemma~\ref{lem:amplitude}, this proves \eqref{eq:deficitcomparison}. Along thin annuli the right-hand side of \eqref{eq:deficitcomparison} tends to zero \cite{vdBDPDBG}, hence $\cE(t)\to\ES(t)$ for every $t\in[0,1)$. The supremum is not attained, since $\cE(t)<\ES(t)$.
\end{proof}

\subsection{Rearrangement and \texorpdfstring{$L^p$}{Lp} norms}
We now turn to the consequences of Theorem~\ref{thm:onehole} for the rearrangement $u^*$ and for the $L^p$ norms of $u$. For instance, \eqref{eq:strip-rearrangement} with $r=1/2$ gives $u^*(|\Om|/2)<1/\sqrt2$, that is, $|\{u>1/\sqrt2\}|<\frac12|\Om|$. Moreover, by equimeasurability,
\begin{equation}
\label{eq:strip-distance}
 \frac2\pi-E(\Om)=
 \int_0^1\left|u^*(r|\Om|)-\cos\frac{\pi r}{2}\right|\,dr .
\end{equation}
Hence, by \eqref{eq:strip-rearrangement}, a sequence of domains with at most one hole is maximizing for $E$ if and only if the functions $r\mapsto u^*(r|\Om|)$ converge to $\cos(\pi r/2)$ uniformly in $(0,1)$. In particular, along thin annuli $|\{u>t\}|/|\Om|\to\frac2\pi\arccos t$ for every $t\in(0,1)$, so that the constant $\frac12$ above is optimal.

The right-hand side of \eqref{eq:strip-rearrangement} is smaller than $1$ only if $E(\Om)>3/(2\pi)$. When $2/\pi-E(\Om)\ge1/(4\pi)$ the following elementary bound is better:
\begin{equation}
\label{eq:strip-uniform}
 \cos\frac{\pi r}{2}-u^*(r|\Om|)\le\sqrt{2-\pi E(\Om)},\qquad 0<r<1.
\end{equation}
To prove it, fix $r_0\in(0,1)$ and let $\eta$ be the value of the difference at $r_0$. Since $u^*$ is nonincreasing and nonnegative, we have $\eta\le\cos(\pi r_0/2)\le\pi(1-r_0)/2$ and $u^*(r|\Om|)\le\cos(\pi r_0/2)-\eta$ for $r\ge r_0$. As the cosine is $\pi/2$-Lipschitz, the difference is at least $\eta-\pi(r-r_0)/2$ on the interval $[r_0,r_0+2\eta/\pi]\subset[r_0,1]$. Integrating over this interval, \eqref{eq:strip-distance} gives $2/\pi-E(\Om)\ge\eta^2/\pi$.

The first inequality in \eqref{eq:strip-rearrangement} is complementary to the comparison result of Kohler-Jobin \cite[Lemma 3]{KJ81} and Chiti \cite[Lemma 2]{chiti}, which holds for every bounded domain and bounds $u^*$ from below by the rearrangement of the first eigenfunction of the disk with the same eigenvalue and the same maximum. That is, $u^*(\sigma)\ge J_0\big(\sqrt{\la\sigma/\pi}\big)$ for $0<\sigma\le\pi j_{0,1}^2/\la$.

The monotonicity in Theorem~\ref{thm:onehole} contains more information than the first inequality in \eqref{eq:strip-rearrangement}. It allows us to compare the $L^p$ norms of $u$ for different values of $p$. For $p\ge0$ put
\[
 c_p=\int_0^1\left(\cos\frac{\pi r}{2}\right)^p\,dr
 =\frac{\Gamma((p+1)/2)}{\sqrt\pi\,\Gamma((p+2)/2)} ,
\]
so that $c_0=1$, $c_1=2/\pi$ and $c_2=1/2$.

\begin{corollary}
\label{cor:strip-moments}
Let $\Om$ be a bounded planar domain with at most one hole. Then the function
\[
 p\longmapsto\frac{1}{c_p|\Om|}\int_\Om u^p\,dx
\]
is strictly decreasing on $[0,\infty)$. Equivalently,
\begin{equation}
\label{eq:strip-moments}
 \frac{\int_\Om u^q\,dx}{\int_\Om u^p\,dx}
 <\frac{c_q}{c_p},\qquad 0\le p<q<\infty .
\end{equation}
The constants are optimal, even among star-shaped domains.
\end{corollary}
\begin{proof}
Let $R(t)=\pi\mu(t)/(2|\Om|\arccos t)$. For $p>0$ the layer cake representation gives $\int_\Om u^p\,dx=p\int_0^1t^{p-1}\mu(t)\,dt$ and $c_p=(2p/\pi)\int_0^1t^{p-1}\arccos t\,dt$. Hence
\[
 \frac{1}{c_p|\Om|}\int_\Om u^p\,dx
 =\frac{\int_0^1 R(t)\,t^{p-1}\arccos t\,dt}
        {\int_0^1 t^{p-1}\arccos t\,dt}.
\]
Let $q>p$. By Theorem~\ref{thm:onehole}, $R$ is strictly decreasing, while $t^{q-p}$ is strictly increasing. Hence Chebyshev's integral inequality with respect to the measure $t^{p-1}\arccos t\,dt$ gives \eqref{eq:strip-moments}. For $p=0$ the assertion follows directly from the first inequality in \eqref{eq:strip-rearrangement}. The optimality is proved at the end of Section~\ref{sec:sharp}.
\end{proof}

For instance, $p=1$ and $q=2$ give $\int_\Om u^2\,dx<(\pi/4)\int_\Om u\,dx$. For convex domains some of these inequalities, in nonstrict form, go back to Payne and Stakgold. The case $p=0$, $q=2$ is \cite[(46)]{payne_stakgold1973}, and the case $p=1$, $q=2$, which follows from \cite[(39)]{payne_stakgold1973}, is quoted in \cite[(2.10)]{GHH}.

Corollary~\ref{cor:strip-moments} is a reverse H\"older inequality normalized by the maximum of $u$, with the strip as comparison domain. The inequalities of Payne--Rayner type are normalized instead by the eigenvalue: for every bounded planar domain and $0<p<q$ one has $\|u\|_{L^q(\Om)}\le K\la^{1/p-1/q}\|u\|_{L^p(\Om)}$, with $K=K(p,q)$ and with equality for disks, and similarly in higher dimensions; see Kohler-Jobin \cite{KJ77,KJ81} and Chiti \cite{chiti}. The former is sharp along the polygons of Section~\ref{sec:sharp}, the latter on the disk.

\begin{remark}[The convex case]
\label{rem:convex}
If $\Om$ is convex, the gradient estimate of Payne and Stakgold gives, by coarea and \eqref{eq:flux},
\begin{equation}
\label{eq:PSlevel}
 -\mu'(t)=\int_{\{u=t\}}\frac{d\cH^1}{|\nabla u|}
 \ge\frac{1}{\la(1-t^2)}\int_{\{u=t\}}|\nabla u|\,d\cH^1
 =\frac{m(t)}{1-t^2}
\end{equation}
for a.e.\ $t$. From this inequality they deduce $E(\Om)\le2/\pi$ \cite[Theorem 3]{payne_stakgold1973}. It also gives $\cE\le\ES$ on $[0,1)$. Indeed, by \eqref{eq:PSlevel} and \eqref{eq:Eprime} we have $\cE'\ge\cE(\cE-t)/(1-t^2)$ a.e., with equality for $\ES$. Hence $z=\cE-\ES$ satisfies $z'\ge cz$ a.e., where $c=(\cE+\ES-t)/(1-t^2)>0$. If $z(t_0)>0$ for some $t_0$, then $z\ge z(t_0)$ in $(t_0,1)$, which is impossible, since both $\cE$ and $\ES$ tend to $1$ as $t\to1$. The argument applies also to smooth mean convex domains in higher dimensions.

The inequality \eqref{eq:PSlevel} holds, with strict sign, for every planar domain with at most one hole, where the gradient estimate may fail. Indeed, the proof of Theorem~\ref{thm:onehole} gives $-\mu'/\mu>\ES/(1-t^2)$ a.e., and $\ES>\cE$ by Proposition~\ref{prop:means}. More generally, for $p\ge0$ put
\[
 m_p(t)=\int_{\Om_t}u^p\,dx,\qquad
 k_p(t)=\int_t^1\frac{\tau^p}{\sqrt{1-\tau^2}}\,d\tau .
\]
Then $m_p/k_p$ is strictly decreasing on $[0,1)$. For $p=0$ this is the first assertion of Theorem~\ref{thm:onehole}, and for $p=1$ it is the monotonicity of $m(t)/\sqrt{1-t^2}$, which is equivalent to \eqref{eq:PSlevel}. To prove it, integrate by parts and use the monotonicity of $\mu(t)/\arccos t$ to get $m_p(t)\le k_p(t)\mu(t)/\arccos t$. Since $-\mu'\sqrt{1-t^2}>\mu/\arccos t$ a.e., we obtain, a.e.\ in $(0,1)$,
\[
 \left(\frac{m_p}{k_p}\right)'
 =-\frac{t^p}{k_p\sqrt{1-t^2}}
 \left(-\mu'\sqrt{1-t^2}-\frac{m_p}{k_p}\right)<0 .
\]
\end{remark}

\section{The remainder term and proof of Theorem \texorpdfstring{\ref{thm:main}}{2}}
\label{sec:remainder}
Throughout this section, except in Remark~\ref{rem:annuli}, $\Om$ is simply connected. We shall use the function
\begin{equation}
\label{eq:HJ}
 H(s)=\frac{P(s)^2}{D(s)},\qquad
 H'(s)=\frac{2\sin s\,P(s)N(s)}{D(s)^2},\qquad 0<s\le\pi/2 .
\end{equation}
The formula for $H'$ follows from $sD-P\sin s=N$. In particular $H'>0$, $H(\pi/2)=2/\pi$ and $H(s)\sim s^3/6$ as $s\downarrow0$. We set $H(0)=0$.

\begin{prop}
\label{prop:remainder}
Let $\Om$ be a bounded simply connected domain of $\R^2$. For every $0\le t<1$ we have
\begin{equation*}
\label{eq:local}
 1-A(t)>\frac{\pi s(t)}{\la\mu(t)}H(s(t)).
\end{equation*}
\end{prop}
\begin{proof}
Put $\Lambda(t)=\la\mu(t)/s(t)$. Below $A',s',\Lambda'$ denote derivatives with respect to $t$, while $H'$ is given by \eqref{eq:HJ}. All differential identities hold a.e.\ in $(0,1)$.

By \eqref{eq:Adot} and \eqref{eq:key} with $\chi=1$,
\begin{equation}
\label{eq:gain}
 \Lambda A'\ge\frac{2\pi PN}{D^2}=\frac{\pi H'(s)}{\sin s}.
\end{equation}
To estimate the variation of $\Lambda$ we use the identity $m'=t\mu'$. Indeed, since
\[
 \la m=\Lambda A\sin s,\qquad \la\mu=\Lambda s,\qquad t=A\cos s,
\]
the terms containing $s'$ cancel in $(\Lambda A\sin s)'=A\cos s\,(\Lambda s)'$. Thus
\begin{equation}
\label{eq:mass}
 P\Lambda'=-\Lambda\frac{A'}A\sin s,\qquad
 -A s'=\frac1{\sin s}-A'\cot s .
\end{equation}
In particular $\Lambda$ is decreasing. Notice that in the strip $\mu/s$ is constant per unit length and $dt=-\sin s\,ds$. These relations suggest comparing $\Lambda(1-A)$ with $\pi H(s)$. We put
\[
 Q(t)=\Lambda(t)(1-A(t))-\pi H(s(t)).
\]
Since $\Lambda\le\Lambda(0)$ and $A(1^-)=1$, $s(1^-)=0$, we have $Q(1^-)=0$. Differentiating and using \eqref{eq:mass} and $\sin s-P=s\cos s$, we obtain
\begin{equation}
\label{eq:Qidentity}
 -A Q'=
 \left(\Lambda A'-\frac{\pi H'(s)}{\sin s}\right)
 +A'\left(\Lambda(1-A)\frac{s\cos s}{P}+\pi H'(s)\cot s\right).
\end{equation}
The first term is nonnegative by \eqref{eq:gain} and the second one is positive. Hence $Q$ is strictly decreasing and $Q(t)>0$ for $0\le t<1$.
\end{proof}

\begin{proof}[Proof of Theorem~\ref{thm:main}]
At $t=0$ we have $\Lambda(0)=2B/\pi$, $A(0)=\pi E(\Om)/2$ and $H(\pi/2)=2/\pi$. Thus $Q(0)>0$ reads
\[
 B\left(\frac2\pi-E(\Om)\right)>2.\qedhere
\]
\end{proof}

Together with Corollary~\ref{cor:strip-moments}, Theorem~\ref{thm:main} gives a remainder term for $\|u\|_{L^p(\Om)}^p$, $p\ge1$, namely
\begin{equation}
\label{eq:strip-moment-deficit}
 \frac{\pi c_p}{B}
 < c_p-\frac1{|\Om|}\int_\Om u^p\,dx
 \le p\left(\frac2\pi-E(\Om)\right).
\end{equation}
Indeed, by Corollary~\ref{cor:strip-moments} the mean of $u^p$ is at most $(\pi c_p/2)E(\Om)$. Hence the middle term is at least $(\pi c_p/2)(2/\pi-E(\Om))$. The upper bound follows from \eqref{eq:strip-distance} and $|a^p-b^p|\le p|a-b|$ for $a,b\in[0,1]$. In particular, for $p=2$,
\[
 \int_\Om u^2\,dx<\frac{|\Om|}{2}-\frac{\pi}{2\la_1(\Om)} ,
 \qquad\text{that is,}\qquad
 \int_\Om|\nabla u|^2\,dx<\frac{B-\pi}{2} .
\]

\begin{remark}[A second-order term]
\label{rem:second}
Since $\Lambda(1-A)>\pi H(s)$, by \eqref{eq:Qidentity} we have
\[
 -Q'\ge\pi J(s)\frac{A'}A,\qquad
 J(s)=H'(s)\cot s+\frac{s\cos s}{P(s)}H(s).
\]
On the other hand, by \eqref{eq:gain}, the monotonicity of $\Lambda$ and \eqref{eq:mass},
\[
 \frac{A'}A\ge\frac{\pi H'(s)}{\Lambda(0)A\sin s}
 \ge-\frac{\pi}{\Lambda(0)}H'(s)s'.
\]
With $K(s)=\int_0^s J(\sigma)H'(\sigma)\,d\sigma$ ($J(s)=O(s)$ at zero), this gives
\[
 -Q'(t)\ge-\frac{\pi^2}{\Lambda(0)}\frac{d}{dt}K(s(t)).
\]
This computation does not require $s$ to be monotone. Integrating from $0$ to $t$ and letting $t\uparrow1$ gives $Q(0)\ge\pi^2 K(\pi/2)/\Lambda(0)$. Hence
\begin{equation*}
\label{eq:second}
 \frac2\pi-E(\Om)\ge\frac2B+\frac{C_2}{B^2},
 \qquad C_2=\frac{\pi^3}{2}\int_0^{\pi/2}J(s)H'(s)\,ds .
\end{equation*}
Numerical integration gives $C_2\simeq4.07970$.
\end{remark}

\begin{remark}[Domains with one hole]
\label{rem:annuli}
For $\mathcal A_\eps=\{1<|x|<1+\eps\}$, \eqref{eq:remainder} fails since, as $\eps\downarrow0$,
\begin{equation}
\label{eq:annuli}
 0<\frac2\pi-E(\mathcal A_\eps)=O(\eps^2),\qquad
 \la_1(\mathcal A_\eps)|\mathcal A_\eps|\sim\frac{2\pi^3}{\eps}.
\end{equation}

To see this, write the radial first eigenfunction as $r^{-1/2}V(\tau)$, where $r=r_0+\eps\tau/\pi$ and $r_0=1+\eps/2$. Then
\[
 -V''=\left(\nu+\frac{\eps^2}{4\pi^2r^2}\right)V,\qquad
 V(\pm\pi/2)=0,\qquad \nu=\frac{\eps^2}{\pi^2}\la_1(\mathcal A_\eps).
\]
The Rayleigh quotient gives $\nu=1+O(\eps^2)$. With $V'(-\pi/2)=1$, variation of constants yields $V(\tau)=\cos\tau+O(\eps^2)$ uniformly. Thus the mean of the eigenfunction is
\[
 \frac1{\pi r_0}\int_{-\pi/2}^{\pi/2} r^{1/2}V(\tau)\,d\tau
 =r_0^{-1/2}\left(\frac2\pi+O(\eps^2)\right)
\]
by oddness of $\tau\cos\tau$. Its maximum is $r_0^{-1/2}(1+O(\eps^2))$, since $\cos\tau\le1-4\tau^2/\pi^2$ on this interval and the first-order correction is $O(\eps|\tau|)$. Evaluating at $\tau=0$ gives the matching lower bound. Now use $|\mathcal A_\eps|=2\pi r_0\eps$ and Theorem \ref{thm:onehole}.
\end{remark}

\begin{remark}[Comparison with \eqref{eq:DProot}]
\label{rem:DPcomparison}
For planar convex domains Theorem~\ref{thm:main} improves \eqref{eq:DProot}. Indeed, let $b=\la_1(\Om)\diam(\Om)^2$. The isodiametric inequality $|\Om|\le\pi\diam(\Om)^2/4$ and the Faber--Krahn inequality $\la_1(\Om)|\Om|\ge\pi j_{0,1}^2$ give $b\ge4j_{0,1}^2>23$. Put $\eps=\pi^2/(2b-\pi^2)$, so that $0<\eps<1$. Since $\sqrt{1-\eps}\ge1-\eps$,
\[
 1-\sqrt{1-\eps}=\frac{\eps}{1+\sqrt{1-\eps}}\le\frac{\eps}{2-\eps}
 =\frac{\pi^2}{4b-3\pi^2}<\frac4b .
\]
The last inequality is equivalent to $(16-\pi^2)b>12\pi^2$, which holds for $b\ge20$. By \eqref{eq:remainder} and the isodiametric inequality we conclude that
\[
 E(\Om)<\frac2\pi-\frac{2}{\la_1(\Om)|\Om|}
 \le\frac2\pi-\frac{8}{\pi b}<\frac2\pi\sqrt{1-\eps}\,,
\]
and the right-hand side is the bound in \eqref{eq:DProot}. Both remainders vanish in the limit of thin domains.
\end{remark}

\section{Sharpness and proof of Theorem \texorpdfstring{\ref{thm:sharp}}{3}}
\label{sec:sharp}

Every rectangle has efficiency $4/\pi^2$, since both factors of its first eigenfunction have mean-to-peak ratio $2/\pi$. In the rectangle $(-L,L)\times(-\pi/2,\pi/2)$ the first eigenvalue is $1+\pi^2/(4L^2)$, and this small excess over $1$ is what bends the eigenfunction $\cos(\pi x_1/2L)\cos x_2$ along the length. We enlarge the rectangle at both ends so that its first eigenvalue is exactly $1$, the first transverse eigenvalue of the strip. The projection of the first eigenfunction onto $\cos x_2$ is then constant along the rectangle, and the efficiency tends to $2/\pi$ as $L\to\infty$ with the slope of the ends fixed, although the area added stays bounded. The notation in this section is local, and we write $(x,y)$ for $(x_1,x_2)$.

\subsection{The choice of the trapezoids}
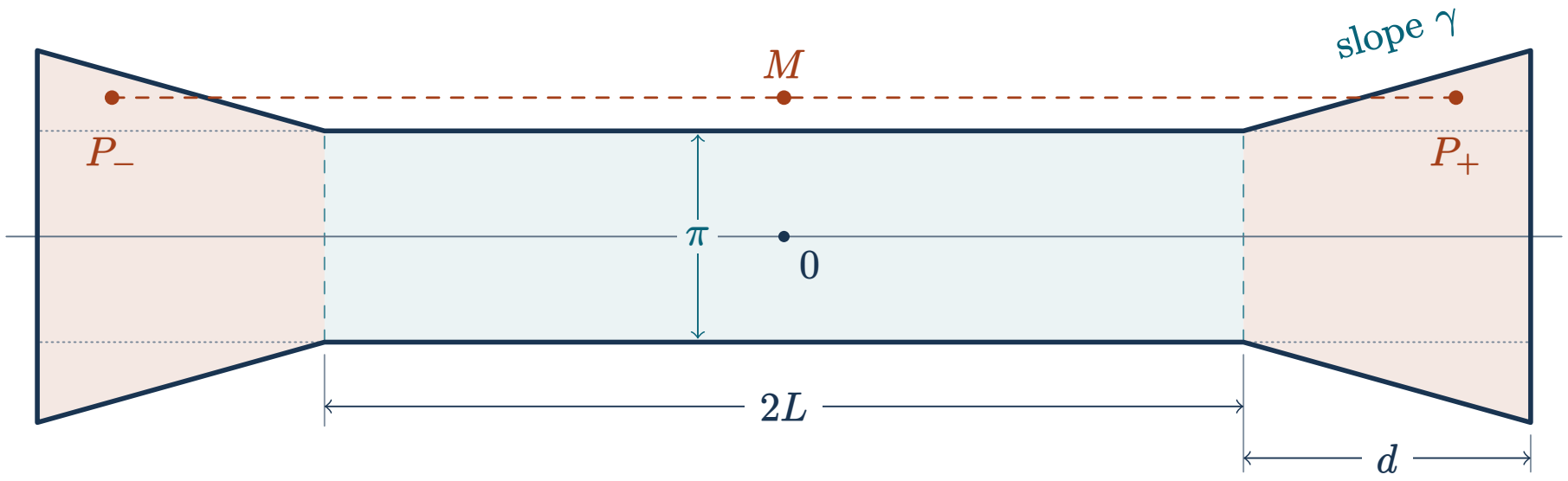
\begin{figure}[htbp]
\centering
\begingroup
\definecolor{trapedge}{HTML}{193451}
\definecolor{trapblue}{HTML}{086479}
\definecolor{trapred}{HTML}{A43F19}
\resizebox{.94\linewidth}{!}{%
\begin{tikzpicture}[x=1cm,y=1cm,font=\small,line cap=round,line join=round]
  \fill[trapblue!8] (-4,-.92) rectangle (4,.92);
  \foreach \signx in {-1,1}{
    \begin{scope}[xscale=\signx]
      \fill[trapred!12] (4,-.92)--(6.5,-1.62)--(6.5,1.62)--(4,.92)--cycle;
      \draw[trapblue!75,dashed] (4,-.92)--(4,.92);
      \draw[trapedge!60,densely dotted] (4,.92)--(6.5,.92);
      \draw[trapedge!60,densely dotted] (4,-.92)--(6.5,-.92);
    \end{scope}
  }
  \draw[trapedge!70,thin] (-6.77,0)--(6.77,0);
  \draw[trapedge,very thick]
     (-6.5,-1.62)--(-4,-.92)--(4,-.92)--(6.5,-1.62)--
     (6.5,1.62)--(4,.92)--(-4,.92)--(-6.5,1.62)--cycle;
  \draw[trapred,semithick,dashed] (-5.85,1.21)--(5.85,1.21);
  \fill[trapred] (-5.85,1.21) circle (1.8pt) node[below=6pt] {$P_-$};
  \fill[trapred] ( 5.85,1.21) circle (1.8pt) node[below=6pt] {$P_+$};
  \fill[trapred] (0,1.21) circle (1.8pt) node[above=1pt] {$M$};
  \draw[<->,trapblue] (-.75,-.89)--(-.75,.89)
    node[midway,fill=trapblue!8,inner sep=2pt] {$\pi$};
  \fill[trapedge] (0,0) circle (1.4pt) node[below right] {$0$};
  \draw[trapedge!55] (-4,-1.03)--(-4,-1.65) (4,-1.03)--(4,-2.05)
    (6.5,-1.73)--(6.5,-2.05);
  \draw[<->,trapedge] (-4,-1.48)--(4,-1.48) node[midway,fill=white] {$2L$};
  \draw[<->,trapedge] (4,-1.93)--(6.5,-1.93) node[midway,fill=white] {$d$};
  \node[trapblue,rotate=15.64,above] at (5.42,1.50) {slope $\gamma$};
\end{tikzpicture}%
}
\endgroup
\caption{The polygon $\Om_d$ with the slope of the ends exaggerated.
The points $P_\pm$ lie in $\Om_d$, while their midpoint $M$ lies outside
$\overline{\Om_d}$.}
\label{fig:trapezoids}
\end{figure}

Let $a=\pi/2$, $L\ge8$ and $0<\gamma\le1/8$. For $d\ge0$ put
\begin{equation*}
\label{eq:trapdomain}
 \Om_d=\{(x,y)\in\R^2\colon |x|<L+d,\quad |y|<a+\gamma(|x|-L)_+\}.
\end{equation*}
Vertical contraction onto $(-L-d,L+d)\times\{0\}$ shows that $\Om_d$ is simply connected. For $d>0$ it is nonconvex, as shown in Figure~\ref{fig:trapezoids}.

\begin{lemma}
\label{lem:traplength}
There exists a unique $d$ such that
\begin{equation}
\label{eq:traplength}
 0<d<2\pi\gamma^{-1/3},\qquad \la_1(\Om_d)=1.
\end{equation}
\end{lemma}
\begin{proof}
For $d=0$ we have $\la_1(\Om_0)>1$. For $d=2\pi\gamma^{-1/3}$ the outer half of the right trapezoid contains a rectangle of length $d/2$ and width $\pi+\gamma d$. Putting $\eta=\gamma^{2/3}\le1/4$, its first eigenvalue is
\[
 \left(\frac{2\pi}{d}\right)^2+\left(\frac{\pi}{\pi+\gamma d}\right)^2
 =\eta+(1+2\eta)^{-2}
 =1-\frac{\eta(3-4\eta^2)}{(1+2\eta)^2}<1 .
\]
By strict domain monotonicity it remains to check continuity. For $0\le d<d'$ set
\[
 \alpha=\frac{L+d'}{L+d},\qquad \beta=1+\frac{\gamma(d'-d)}a,
 \qquad T(x,y)=(\alpha x,\beta y).
\]
Since $|x|-|x|/\alpha\le d'-d$ for $|x|\le L+d'$, we have
$\Om_d\subset\Om_{d'}\subset T(\Om_d)$. A change of variables in the Rayleigh quotient yields
\[
 \frac{\la_1(\Om_d)}{\max\{\alpha,\beta\}^2}
 \le\la_1(\Om_{d'})\le\la_1(\Om_d),
\]
which proves the assertion.
\end{proof}

\subsection{An integral comparison on vertical sections}
On each vertical section of the rectangle the first eigenfunction of $\Om_d$, normalized as in \eqref{eq:dirichlet}, has a larger integral than $\cos y$.

\begin{lemma}
\label{lem:trapcomparison}
Let $d$ satisfy \eqref{eq:traplength} and let $u$ be the positive first
Dirichlet eigenfunction of $\Om_d$ with $\|u\|_\infty=1$. Then
\[
 \int_0^{\pi/2}u(x,y)\,dy>1\qquad (|x|<L).
\]
In particular, $E(\Om_d)>4L/|\Om_d|$.
\end{lemma}

\begin{proof}
By symmetry $u$ is even in both variables. Its maximum
lies on the horizontal axis. Indeed, reflection across $y=c>0$ maps the
part of $\Om_d$ above this line into $\Om_d$. On this part the difference $z$ between the reflected
function and $u$ has nonnegative boundary values and solves
$-\Delta z=z$. Since the first eigenvalue there is greater than $1$,
the maximum principle gives $u(x,0)\ge u(x,2c)$ whenever $(x,2c)\in\Om_d$.

For $|x|<L+d$ define
\[
 F(x)=\int_0^a u(x,y)\cos y\,dy .
\]
Let $\psi\in C_c^\infty(-L-d,L+d)$. Testing $-\Delta u=u$ with $\psi(x)\cos y$ on $|y|<a$, extended by zero
elsewhere, gives
\[
 \int_{-L-d}^{L+d} F'(x)\psi'(x)\,dx
   =\int_{-L-d}^{L+d} u(x,a)\psi(x)\,dx .
\]
Thus $F''(x)=-u(x,a)\le0$ in the weak sense. Since $F$ is even and $u(x,a)=0$ for
$|x|\le L$, we have $F(x)=F(0)$ there and $F(x)\le F(0)$ everywhere.

We compare $u$ with the multiple of $\cos y$ having the same projection on $|x|<L$. Set
\[
 C=\frac{4F(0)}{\pi},\qquad
 W(x,y)=\int_0^y\big(C\cos\sigma-u(x,\sigma)\big)\cos\sigma\,d\sigma .
\]
In $\mathcal R=(-L-d,L+d)\times(0,a)$, integration by parts and $u_y(x,0)=0$ give
\[
 W_{xx}=u_y\cos y+u\sin y,\qquad
 \Delta W+2\tan y\,W_y=0 .
\]
On the upper side $W(x,a)=F(0)-F(x)\ge0$. On the lower side $W=0$,
and on the two vertical sides $W>0$ for $y>0$. Since $W$ is continuous on $\overline{\mathcal R}$ and $\tan y$ is locally bounded in $\mathcal R$, a nonpositive interior minimum would imply that $W$ is constant. Hence $W>0$ in $\mathcal R$.

At $y=0$ we have $C-u(x,0)=W_y(x,0)\ge0$, whence $C\ge1$.
For $|x|<L$ we also have $W(x,a)=0$, so that
\[
 |W(x,y)|\le(C+1)\int_y^a\cos\sigma\,d\sigma=O((a-y)^2)
 \qquad\text{as }y\uparrow a .
\]
In particular $W(x,y)/\cos y\to0$ as $y\uparrow a$. Integrating by parts gives
\[
 \int_0^a u(x,y)\,dy-C
 =-\int_0^a\frac{W_y(x,y)}{\cos y}\,dy
 =\int_0^a W(x,y)\frac{\sin y}{\cos^2y}\,dy>0 .
\]
Since $C\ge1$, integration over $(-L,L)$ and symmetry give $\int_{\Om_d}u>4L$.
\end{proof}

\begin{proof}[Proof of Theorem~\ref{thm:sharp}]
For $d$ as in Lemma~\ref{lem:traplength} we have
\begin{equation*}
\label{eq:traparea}
 B=B(\Om_d)=|\Om_d|=2\pi L+2d(\pi+\gamma d).
\end{equation*}
Since $d<2\pi\gamma^{-1/3}$ and $\gamma d<2\pi\gamma^{2/3}\le\pi/2$, we obtain \eqref{eq:trapB}. By Theorem~\ref{thm:main} and Lemma~\ref{lem:trapcomparison},
\begin{equation}
\label{eq:trapeff}
 \frac2B<\frac2\pi-E(\Om_d)
 <\frac2\pi\,\frac{B-2\pi L}{B}
 <\frac{12\pi\gamma^{-1/3}}B .
\end{equation}
For $\gamma=1/8$ we have $B\to\infty$ as $L\to\infty$, and the deficit lies between $2/B$ and $24\pi/B$. This proves both optimality assertions in the simply connected case.

For $\gamma\le1/L$ the function $h(x)=a+\gamma(x-L)_+$ satisfies
$h(\vartheta x)\ge\vartheta h(x)$ for $x>0$ and $0<\vartheta<1$. Indeed, $h(x)/x$ is decreasing since $a-\gamma L>0$. By symmetry $\Om_d$ is star-shaped with respect to the origin. Taking $\gamma=1/L$ in \eqref{eq:trapeff} we obtain $2/\pi-E(\Om_d)<6L^{-2/3}$. In both classes the supremum is not attained by Theorem~\ref{thm:onehole}.
\end{proof}

We conclude with the optimality assertions for the $L^p$ norms. Along the star-shaped polygons with $\gamma=1/L$ the functions $r\mapsto u^*(r|\Om|)$ converge uniformly to $\cos(\pi r/2)$ by \eqref{eq:strip-rearrangement}. Hence the mean of $u^p$ tends to $c_p$ for every $p>0$, and the constants in \eqref{eq:strip-moments} are optimal. For $\gamma=1/8$, \eqref{eq:trapeff} and \eqref{eq:strip-moment-deficit} show that the middle term of \eqref{eq:strip-moment-deficit} lies between $\pi c_p/B$ and $24\pi p/B$. Thus the order $B^{-1}$ is optimal for every $p\ge1$ among simply connected domains.

\begin{remark}[Analytic boundary]
\label{rem:analytic}
The polygons can be replaced by nonconvex domains with analytic boundary, by an approximation argument. Let $\phi$ map the unit disk $\mathbb D$ conformally onto $\Om_d$, with $\phi(0)=0$, and let $G_r=\phi(r\mathbb D)$ for $0<r<1$. The domains $G_r$ increase to $\Om_d$ as $r\uparrow1$, and one checks that $B(G_r)\to B(\Om_d)$ and $E(G_r)\to E(\Om_d)$. Hence the strict inequalities \eqref{eq:trapB} and \eqref{eq:order} persist for $r$ sufficiently close to $1$. For such $r$ the domain $G_r$ contains $P_\pm$ in Figure~\ref{fig:trapezoids} and misses their midpoint, and by Schwarz's lemma it is star-shaped about $0$ whenever $\Om_d$ is.
\end{remark}

\section{An application to convex domains}
\label{sec:convex}
Among planar convex domains the efficiency has a maximum, which is strictly less than $2/\pi$ \cite[Theorem 5]{DP}. The proof in \cite{DP} relies on the asymptotic analysis of thin domains and gives no explicit value. As an application of Theorem~\ref{thm:onehole} and Proposition~\ref{prop:onelevel} we give a direct proof, with an explicit constant, that the supremum is less than $2/\pi$.

\begin{prop}
\label{prop:convex}
Let $\Om\subset\R^2$ be a bounded convex domain. Then
\[
 E(\Om)<\frac2\pi-c,
\]
where
\[
 c=\frac2\pi\int_0^{1/2}\alpha(1-2\alpha)\sin\alpha\,d\alpha
 =\frac2\pi\Big(4-4\cos\frac12-\sin\frac12\Big)>0 .
\]
\end{prop}
\begin{proof}
By scaling we may assume $\la_1(\Om)=1$. Let $\delta=\diam\Om$. In what follows $t=\cos\alpha$ with $0<\alpha<\pi/2$, so that
\begin{equation}
\label{eq:Ealpha}
 E(\Om)=\frac1{|\Om|}\int_0^1\mu(t)\,dt
 =\frac1{|\Om|}\int_0^{\pi/2}\mu(\cos\alpha)\sin\alpha\,d\alpha .
\end{equation}
Since $\mu(t)/\arccos t$ is strictly decreasing by Theorem~\ref{thm:onehole}, and its value at $t=0$ is $2|\Om|/\pi$,
\begin{equation}
\label{eq:allalpha}
 \mu(\cos\alpha)<\frac{2\alpha}{\pi}\,|\Om| .
\end{equation}
Inserting \eqref{eq:allalpha} in \eqref{eq:Ealpha} for every $\alpha$ gives $E(\Om)<2/\pi$. We improve \eqref{eq:allalpha} for $\alpha<1/2$, that is, on the high levels.

\emph{Step 1.} We claim that, for every regular value $t=\cos\alpha$,
\begin{equation}
\label{eq:high}
 \mu(\cos\alpha)<2\delta\alpha^2 .
\end{equation}
By the estimate of Andrews and Clutterbuck \cite[Theorem 1.5]{AC}, for $x\ne y$ in $\Om$,
\begin{equation}
\label{eq:AC}
 \big(\nabla\log u(y)-\nabla\log u(x)\big)\cdot\frac{y-x}{|y-x|}
 \le-\frac{2\pi}{\delta}\tan\frac{\pi|y-x|}{2\delta} .
\end{equation}
In particular $\log u$ is concave, and $\Om_t$ is convex. Let $x,y\in\de\Om_t$ with $|x-y|=\diam\Om_t=2h$, and let $z$ be their midpoint and $e=(y-x)/(2h)$. By \eqref{eq:AC}, the derivative of $\tau\mapsto\log u(z+\tau e)+\log u(z-\tau e)$ is at most $-(2\pi/\delta)\tan(\pi\tau/\delta)$ on $(0,h)$. Integrating, $t^2=u(x)u(y)\le u(z)^2\cos^2(\pi h/\delta)\le\cos^2(\pi h/\delta)$, that is, $\diam\Om_t\le2\delta\alpha/\pi$. The perimeter of a planar convex set is $\pi$ times its mean width, so that $\ell(t)\le\pi\diam\Om_t\le2\delta\alpha$. On the other hand, Proposition~\ref{prop:onelevel} and \eqref{eq:Arange} give $\mu(t)/\ell(t)=\theta(t)<s(t)<\alpha$, since $\cos s=t/A>t$. This proves \eqref{eq:high}.

\emph{Step 2.} We claim that
\begin{equation}
\label{eq:areadiam}
 |\Om|\ge\frac\pi2\,\delta .
\end{equation}
Let $p,q\in\de\Om$ with $|p-q|=\delta$, and let $w$ be the length of the projection of $\Om$ onto a line orthogonal to $q-p$. Then $\Om$ is contained in a strip of width $w$, and $1=\la_1(\Om)\ge\pi^2/w^2$. The two triangles with base the segment from $p$ to $q$ and third vertex at a point of $\overline\Om$ with the largest, respectively the smallest, projection are contained in $\overline\Om$. Their total area is $w\delta/2\ge\pi\delta/2$.

\emph{Step 3.} By \eqref{eq:high} and \eqref{eq:areadiam} we have $\mu(\cos\alpha)<(4/\pi)|\Om|\alpha^2$ for a.e.\ $\alpha$. This improves \eqref{eq:allalpha} for $\alpha<1/2$. Using it in \eqref{eq:Ealpha} for $\alpha<1/2$, and \eqref{eq:allalpha} for the other values, we obtain
\[
 E(\Om)<\frac2\pi-\int_0^{1/2}\Big(\frac{2\alpha}{\pi}-\frac{4\alpha^2}{\pi}\Big)\sin\alpha\,d\alpha
 =\frac2\pi-c .\qedhere
\]
\end{proof}

Proposition~\ref{prop:convex} recovers, by a direct argument and with an explicit constant, the strict inequality $\max E<2/\pi$ among planar convex domains proved in \cite[Theorem 5]{DP}. We have $c\simeq0.0065$; we did not try to optimize the constant.

 \subsection*{Acknowledgments}
The author is a member of the Gruppo Nazionale per l'Analisi Matematica, la Probabilit\`a e le loro Applicazioni (GNAMPA) of the Istituto Nazionale di Alta Matematica (INdAM).

\subsection*{AI Usage Declaration}
The author used ChatGPT (OpenAI) and Claude (Anthropic) to develop and discuss proof strategies, check technical steps and assist in drafting and revising the manuscript. The author retains full responsibility for the content of the manuscript.

\end{document}